\documentclass[11pt, a4paper]{amsart}
\usepackage{amsmath}
\usepackage{geometry,amsthm,graphics,tabularx,amssymb}
\usepackage[cmyk]{xcolor}
\usepackage{appendix}
\usepackage{amscd}
\usepackage{bm}
\usepackage[colorlinks=true,linkcolor=blue,citecolor=blue,urlcolor=blue]{hyperref}
\usepackage{enumitem}

\makeatletter
\newcommand*{\rom}[1]{\expandafter\@slowromancap\romannumeral #1@}
\makeatother

\numberwithin{equation}{section}
\newtheorem{theorem}{Theorem}[section]
\newtheorem{lemma}[theorem]{Lemma}
\newtheorem{proposition}[theorem]{Proposition}
\newtheorem{corollary}[theorem]{Corollary}
\theoremstyle{definition}
\newtheorem{definition}[theorem]{Definition}
\theoremstyle{remark}
\newtheorem{remark}[theorem]{Remark}

\newcommand{\A}{\mathcal A}

\newcommand{\C}{\mathbb C}
\newcommand{\Z}{\mathbb Z}

\newcommand{\g}{\mathfrak g}
\newcommand{\h}{\mathfrak h}

\newcommand{\tg}{\widetilde{\mathfrak g}}
\newcommand{\thh}{\widetilde{\mathfrak h}}

\newcommand{\End}{\operatorname{End}}
\newcommand{\op}{\mathrm{op}}

\makeatletter
\renewcommand*{\l@section}{%
  \addvspace{0.3em\@plus\p@}%
  \@tocline{1}{0pt}{1pc}{5pc}{}%
}
\renewcommand*{\l@subsection}{%
  \@tocline{2}{0.2em}{2pc}{5pc}{}%
}
\makeatother
\begin{document}
\title[Integrable modules for $\widetilde{\mathfrak{sl}}_N(\C_q)$]{Classification of integrable representations for extended affine Lie algebras coordinated by quantum tori}
\author{Xin Huang}
\address{School of Mathematics, Hefei University of Technology, Hefei, China 230009}
 \email{xinhuang@hfut.edu.cn}

\author{Ruling Zhou}
\address{School of Mathematical Sciences, Xiamen University,
 Xiamen, China 361005}
  \email{zhouruling@stu.xmu.edu.cn}
\begin{abstract}
In this paper, we classify irreducible integrable modules with finite-dimensional weight spaces and trivial central action for nullity $2$ extended affine Lie algebras of type~$A$ coordinated by irrational quantum tori. 
\end{abstract}

\maketitle

\section{Introduction}
Extended affine Lie algebras (EALAs for short) are natural generalizations of finite-dimensional simple Lie algebras and affine Kac--Moody algebras \cite{AABGP}. Each EALA has a nonnegative integer invariant, called its nullity. The EALAs of nullity $0$ are the finite-dimensional simple Lie algebras, and those of nullity $1$ are precisely the affine Kac--Moody algebras \cite{AABGP,ABGP1997}. The structure of EALAs has been studied extensively; see \cite{ABFP2009,ABP2014,BGK,CNP,Neher2004} and the references therein.

Integrable modules are among the most fundamental objects in the representation theory of finite-dimensional simple Lie algebras and affine Kac--Moody algebras. For finite-dimensional simple Lie algebras, irreducible integrable modules are highest weight modules classified by dominant integral weights \cite{Humphreys}. In the affine setting, Chari and Pressley showed that every irreducible integrable module with finite-dimensional weight spaces is a highest or lowest weight module, or a loop module \cite{Chari,ChariPressley,ChariPressleyTwisted}. These results naturally motivate the classification of irreducible integrable modules with finite-dimensional weight spaces for EALAs of higher nullity.

Roughly speaking, due to the results of  \cite{ABFP2009} and \cite{Neher2004}, every maximal EALA  of nullity $\ge 2$ is either a (twisted) toroidal EALA or an EALA of type $A$ coordinated by an irrational quantum torus. For the former class, the classification of irreducible integrable modules with finite-dimensional weight spaces has been studied under certain assumptions in \cite{ChenLiTan2021,RaoSharmaBatra2020,TantubayBatra2023}. For the latter class in nullity $2$, Rao \cite{Rao2004} showed that every irreducible integrable module with nontrivial central action and finite-dimensional weight spaces is, up to an automorphism twist, either a highest or a lowest weight module; unitarity and explicit realizations of these modules were studied in \cite{Rao2003,ChenTan2013}. However, the case of trivial central action has remained open. In this paper, we resolve this case and thereby complete the classification of irreducible integrable modules with finite-dimensional weight spaces for these algebras.

It is remarkable that, in  the trivial central action case, the classification for EALAs of type $A$ coordinated by irrational quantum tori is much more complicated  than that for toroidal EALAs, due to the noncommutativity of the coordinating algebras.
As pointed out by Rao \cite{Rao2004}, ``In the commuting case it is
easy and the module is isomorphic to a subspace of Laurent polynomial ring. But in the
quantum case it is tough.'' In fact, the problem further reduces to the classification
of graded modules with finite-dimensional homogeneous
components over certain (noncommutative) associative algebras \cite{Miki2004,Miki2005}
(see also Section~\ref{sec:rank-one}).



In what follows, we state the main result of this paper. Let $N\ge 2$ be an integer, and let $q\in\C^\times$ be not a root of unity. The quantum torus $\C_q$ is the unital associative $\C$-algebra generated by $t_1^{\pm 1}, t_2^{\pm 1}$ subject to the relations
\[
    t_1t_2=qt_2t_1,\qquad t_it_i^{-1}=t_i^{-1}t_i=1\quad (i=1,2).
\]
Denote by $\mathfrak{gl}_N(\C_q)$ the general linear Lie algebra over $\C_q$, and write $\mathfrak{sl}_N(\C_q)$ for its derived subalgebra. Let $\widehat{\mathfrak{sl}}_N(\C_q) = \mathfrak{sl}_N(\C_q) \oplus \C \mathbf{c}_1 \oplus \C \mathbf{c}_2$ be the universal central extension of $\mathfrak{sl}_N(\C_q)$ with Lie bracket given in \eqref{eq:bracketslncq}. Adjoining the degree derivations $\mathbf{d}_1,\mathbf{d}_2$ with respect to $t_1,t_2$, we obtain the EALA
\[
    \widetilde{\mathfrak{sl}}_N(\C_q) = \widehat{\mathfrak{sl}}_N(\C_q) \oplus \C \mathbf{d}_1 \oplus \C \mathbf{d}_2
\]
of type $A_{N-1}$ and nullity $2$ (see~\cite{BGK}).

The natural $\Z^2$-grading on $\C_q$ given by $\deg(t_1^{m_1}t_2^{m_2})=(m_1,m_2)$  induces entrywise $\Z^2$-gradings on $\C_q^N$, $\mathfrak{gl}_N(\C_q)$, and $\mathfrak{sl}_N(\C_q)$. We consider five classes of $\Z^2$-graded $\mathfrak{sl}_N(\C_q)$-modules. The first four are the trivial module $\C$ (concentrated in degree $(0,0)$), the natural module $\C_q^N$, its restricted dual $(\C_q^N)^\vee$, and the adjoint module $\mathfrak{sl}_N(\C_q)$. For the fifth, given $\bm{u}=(u_1,u_2)\in(\C^\times)^2$, the assignment
\begin{equation}\label{eq:tau}
    t_1\mapsto u_1t_1,\qquad t_2\mapsto u_2t_2
\end{equation}
determines a degree-preserving automorphism $\tau_{\bm u}$ of $\C_q$, which extends entrywise to $\mathfrak{gl}_N(\C_q)$ and preserves $\mathfrak{sl}_N(\C_q)$ (still denoted by $\tau_{\bm u}$). Let $\mathfrak{gl}_N(\C_q)^{\tau_{\bm u}}$ be the $\Z^2$-graded $\mathfrak{sl}_N(\C_q)$-module with underlying graded space $\mathfrak{gl}_N(\C_q)$ and action
\[
    x\cdot y=xy-y\tau_{\bm u}(x)
    \qquad
    \text{for all } x\in\mathfrak{sl}_N(\C_q),\ y\in\mathfrak{gl}_N(\C_q).
\]

For $\bm\beta=(\beta_1,\beta_2)\in\C^2$, each of these graded $\mathfrak{sl}_N(\C_q)$-modules becomes a $\widetilde{\mathfrak{sl}}_N(\C_q)$-module by setting
\[
    \mathbf{c}_i\cdot w = 0,\qquad \mathbf{d}_i\cdot w = (m_i+\beta_i)w
\]
for every homogeneous element $w$ of degree $(m_1,m_2)\in\Z^2$ and $i=1,2$. We denote the resulting $\widetilde{\mathfrak{sl}}_N(\C_q)$-modules by
\begin{equation}\label{eq:moducla}
    \C_{\bm\beta},\quad (\C_q^N)_{\bm\beta},\quad (\C_q^N)^\vee_{\bm\beta},\quad \mathfrak{sl}_N(\C_q)_{\bm\beta},\quad \mathfrak{gl}_N(\C_q)^{\tau_{\bm u}}_{\bm\beta},
\end{equation}
respectively.

Set $q^\Z:=\{q^k\mid k\in\Z\}$. Our main result is the following.
\begin{theorem}\label{thm:main-intro}
Every $\widetilde{\mathfrak{sl}}_N(\C_q)$-module in \eqref{eq:moducla} with $\bm\beta\in\C^2$ and $\bm u\in(\C^\times)^2\setminus(q^\Z\times q^\Z)$ is irreducible and integrable, with finite-dimensional weight spaces and trivial central action. Conversely, every irreducible integrable $\widetilde{\mathfrak{sl}}_N(\C_q)$-module with finite-dimensional weight spaces and trivial central action is isomorphic to one of them.
\end{theorem}

The paper is organized as follows.
In Section~\ref{sec:2}, we recall the quantum torus and
the associated EALA of type $A_{N-1}$. In Section~\ref{sec:reduction}, we introduce the notions of  highest weight modules and integrable modules. Then we show that every irreducible integrable module with finite-dimensional weight spaces  and trivial central action is a highest weight module.
In Section~\ref{sec:rank-one}, we use Miki's results to descend the highest weight spaces to modules for certain subquotient algebras of $\mathcal{U}(\widetilde{\mathfrak{sl}}_N(\C_q))$, which can be identified  with tensor products
of symmetric tensor powers of $\C_q$ and $\C_q^{\mathrm{op}}$. In terms of these quotient algebras, we determine the possible highest weights and classify the corresponding highest weight spaces in Section~\ref{sec:5}. Finally, the proof of Theorem~\ref{thm:main-intro} is completed
in Section~\ref{sec:6}.

Throughout the paper, all algebras and modules are over the field $\C$ of complex numbers.
We denote by $\Z$, $\mathbb{N}$,  and $\C^\times$
the sets of integers, nonnegative integers,
 and nonzero complex numbers, respectively.
For any $\bm a\in\C^2$, we write $\bm a=(a_1,a_2)$. For a Lie algebra $\mathfrak t$, we denote by
$\mathcal U(\mathfrak t)$ its universal enveloping algebra.
For a $\Z^2$-graded associative algebra $\mathcal A$, we denote by $\mathcal A^{\mathrm{op}}$ its opposite algebra equipped with the same grading.
We write $a^{\mathrm{op}}$ for the element of
$\mathcal A^{\mathrm{op}}$ corresponding to $a\in\mathcal A$.
For a $\Z^2$-graded module $M$, we denote by $M_{\bm m}$
its homogeneous component of degree $\bm m\in\Z^2$.

\section{Extended affine Lie algebras coordinated by quantum tori}\label{sec:2}
Let $N\geq2$, and fix $q\in\C^\times$ that is not a root of unity. In this section, we recall the EALA of type $A_{N-1}$ coordinated by the quantum torus associated with $q$.

Let $\C_q$ be the quantum torus defined in the introduction. Write $\bm m=(m_1,m_2)$ and $t^{\bm m}:=t_1^{m_1}t_2^{m_2}$ for every $\bm m\in\Z^2$. Then 
 $\{t^{\bm m}\mid\bm m\in\Z^2\}$ forms a basis of $\C_q$ and 
  \[
     t^{\bm m}t^{\bm n}=q^{-m_2n_1}t^{\bm m+\bm n}
 \]
 for all $\bm m,\bm n\in\Z^2$. In addition, the algebra $\C_q$ carries a natural $\Z^2$-grading given by
\begin{align}\label{eq:gradcq}
    \C_q=\bigoplus_{\bm m\in\Z^2}(\C_q)_{\bm m}
    \quad
    \big((\C_q)_{\bm m}:=\C t^{\bm m}\big).
\end{align}

For $1\leq i,j\leq N$ and $a\in\C_q$, we denote by $E_{i,j}a$ the $N\times N$ matrix whose $(i,j)$-entry is $a$ and all other entries are $0$. 
Consider the two-dimensional central extension
\[
    \widehat{\mathfrak{gl}}_N(\C_q)
    =\mathfrak{gl}_N(\C_q)
     \oplus\C\mathbf{c}_1\oplus\C\mathbf{c}_2
\]
of  $\mathfrak{gl}_N(\C_q)$, where $\mathbf{c}_1,\mathbf{c}_2$ are central and the Lie bracket is given by
\begin{align}\label{eq:bracketslncq}
    [E_{i,j}t^{\bm m},E_{k,\ell}t^{\bm n}]
    &=
    \delta_{j,k}q^{-m_2n_1}E_{i,\ell}t^{\bm m+\bm n}
    -\delta_{i,\ell}q^{-n_2m_1}E_{k,j}t^{\bm m+\bm n}
    \notag\\
    &\quad+
    \delta_{j,k}\delta_{i,\ell}
    \delta_{m_1+n_1,0}\delta_{m_2+n_2,0}
    q^{-m_2n_1}(m_1\mathbf{c}_1+m_2\mathbf{c}_2)
\end{align}
for $1\leq i,j,k,\ell\leq N$ and $\bm m,\bm n\in\Z^2$.
By adding the degree derivations $\mathbf{d}_1,\mathbf{d}_2$ to $\widehat{\mathfrak{gl}}_N(\C_q)$, we obtain the Lie algebra
\[
    \widetilde{\mathfrak{gl}}_N(\C_q)
    =\widehat{\mathfrak{gl}}_N(\C_q)
     \oplus\C \mathbf{d}_1\oplus\C \mathbf{d}_2,
\]
with the additional Lie brackets
\[
    [\mathbf{d}_r,E_{i,j}t^{\bm m}]=m_rE_{i,j}t^{\bm m},
    \qquad
    [\mathbf{d}_r,\mathbf{c}_s]=[\mathbf{d}_r,\mathbf{d}_s]=0
\]
for $r,s \in \{1,2\}$, $1\leq i,j\leq N$, and $\bm m\in\Z^2$.

Set
\[
    \g:=\mathfrak{sl}_N(\C_q)
    =[\mathfrak{gl}_N(\C_q),\mathfrak{gl}_N(\C_q)],
\]
and view $\mathfrak{sl}_N(\C)$ as a subalgebra of it in a natural way.
Define the subalgebras
\[
    \widehat{\g}
    :=\g\oplus\C\mathbf{c}_1\oplus\C\mathbf{c}_2\subset \widehat{\mathfrak{gl}}_N(\C_q)
    \quad\textrm{and}\quad
    \tg
    :=\widehat{\g}\oplus\C \mathbf{d}_1\oplus\C \mathbf{d}_2\subset \widetilde{\mathfrak{gl}}_N(\C_q).
\]
Then $\tg$ is an EALA of type $A_{N-1}$ with nullity two \cite{AABGP}. It is straightforward to see that the set
\begin{align}\label{eq:basis}
    \{E_{i,j}t^{\bm m},~E_{k,\ell}&,~
    h_r,~
      \mathbf{c}_1,~\mathbf{c}_2,~\mathbf{d}_1,~\mathbf{d}_2
      \mid \bm m\in\Z^2\setminus\{\bm0\},~1\leq i,j\leq N,\\
    &1\leq r\leq N-1,~1\leq k\neq \ell\leq N\}\notag
\end{align}
forms a basis of $\tg$, where $\bm 0:=(0,0)$ and $h_r:=E_{r,r} - E_{r+1,r+1}$. Moreover, the adjoint actions of $\mathbf{d}_1$ and $\mathbf{d}_2$ induce a $\Z^2$-grading
\[
    \tg
    =\bigoplus_{\bm m\in\Z^2}
      \tg_{\bm m},
\]
where
\begin{align}\label{eq:z2grad}
    \tg_{\bm0}
        =\mathfrak{sl}_N(\C)
          \oplus\C\mathbf{c}_1\oplus\C\mathbf{c}_2
          \oplus\C\mathbf{d}_1\oplus\C\mathbf{d}_2,\quad
    \tg_{\bm m}
        =\bigoplus_{1\leq i,j\leq N}
          \C E_{i,j}t^{\bm m}
          \qquad(\bm m\ne\bm0).
\end{align}

Note that $\h = \bigoplus_{i=1}^{N-1} \C h_i$ is a Cartan subalgebra of $\mathfrak{sl}_N(\C)$. Define $\varepsilon_i\in\h^\ast$ $(1\leq i\leq N)$ and $\omega_i\in\h^\ast$ ($1\leq i<N$) by
\[ \varepsilon_i(h_j)=\delta_{i,j}-\delta_{i,j+1},\quad \omega_i(h_j)=\delta_{i,j} \qquad (1\leq j\leq N-1).\]
Then 
\[\Delta:=\{\varepsilon_i-\varepsilon_j\mid 1\leq i\neq j\leq N\}\quad\textrm{and}\quad P^+:=\sum_{i=1}^{N-1}\mathbb{N}\omega_i\] 
are the root system of $\mathfrak{sl}_N(\C)$ with respect to $\h$ and the set of dominant integral weights, respectively. We also set $Q^+:=\sum_{i=1}^{N-1}\mathbb{N}(\varepsilon_i-\varepsilon_{i+1})$.

Set \begin{equation}\label{eq:cartan}
    \thh := \h \oplus \C\mathbf{c}_1 \oplus \C\mathbf{c}_2 \oplus \C \mathbf{d}_1 \oplus \C \mathbf{d}_2,
\end{equation}
an abelian $\operatorname{ad}$-diagonalizable  subalgebra of $\tg$.
We identify each linear functional on $\h$ with its zero extension
to $\thh$, vanishing on
$\mathbf{c}_1,\mathbf{c}_2,\mathbf{d}_1,\mathbf{d}_2$.
Define $\delta_i\in\thh^\ast$ ($i=1,2$) by
\[
    \delta_i|_{\h\oplus\C\mathbf{c}_1\oplus\C\mathbf{c}_2}=0,\quad
    \delta_i(\mathbf{d}_j)=\delta_{i,j} \qquad (j=1,2).
\]
With respect to $\thh$,
$\tg$ admits the root space decomposition
\[
    \tg
    =\thh
     \oplus\left(\bigoplus_{\alpha\in\widetilde{\Delta}}
                  \tg_\alpha\right),
\]
where 
\begin{align*}
    \widetilde{\Delta}
    =\{\gamma+m_1\delta_1+m_2\delta_2
          \mid \gamma \in\Delta,\ \bm m\in\Z^2\}\cup\{m_1\delta_1+m_2\delta_2
            \mid \bm m\in\Z^2\setminus\{\bm0\}\}
\end{align*}
is the set of nonzero roots.
 The corresponding root spaces are
\begin{equation}\label{eq:rootspace}
\begin{aligned}
    \tg_{\varepsilon_i-\varepsilon_j
                             +m_1\delta_1+m_2\delta_2}
     &=\C E_{i,j}t^{\bm m},
     \quad 1\leq i\ne j\leq N,\ \bm m \in \Z^2,\\
    \tg_{m_1\delta_1+m_2\delta_2}
     &=\sum_{i=1}^N\C E_{i,i}t^{\bm m},
     \quad\bm m\ne\bm0.
\end{aligned}
\end{equation}

Finally, $\tg$ admits a natural
triangular decomposition
\begin{align}\label{eq:dec}
    \tg
    =\tg_{-}
     \oplus\tg_{0}
     \oplus\tg_{+},
\end{align}
where
\[
    \tg_{\pm}
    =\sum_{\substack{1\leq i,j\leq N\\ \pm(i-j)<0}}
      \sum_{\bm m\in\Z^2}\C E_{i,j}t^{\bm m}
    \quad\textrm{and}\quad
    \tg_{0}
    =\thh
     +\sum_{i=1}^N
      \sum_{\bm m\in\Z^2\setminus\{\bm0\}}\C E_{i,i}t^{\bm m}.
\]

\section{Integrable $\tg$-modules}\label{sec:reduction}

In this section, we establish some basic properties of integrable $\tg$-modules with finite-dimensional weight spaces and trivial central action.

A $\tg$-module (resp.\ $\tg_0$-module) $V$ is called a weight module if
\[
    V = \bigoplus_{\mu\in\thh^\ast} V_{\mu},
    \qquad
    V_{\mu} := \{v \in V \mid hv = \mu(h)v \text{ for all } h \in \thh\},
\]
and we write $P(V) := \{\mu \in \thh^\ast \mid V_{\mu} \neq 0\}$ for the set of weights. A $\tg$-module (resp.\ $\tg_0$-module) $V$ is said to be of level $\bm{0}$ if $\mathbf{c}_1$ and $\mathbf{c}_2$ act trivially on $V$.


\begin{definition}
A $\tg$-module $V$ is called a highest weight module if there exists a nonzero vector $v \in V$ such that $ \tg_+v = 0$, $V = \mathcal{U}(\tg)v$,
and $\mathcal{U}(\tg_0)v$ is an irreducible weight $\tg_0$-module of level $\bm{0}$.
\end{definition}

Let $T$ be an irreducible weight $\tg_0$-module of level $\bm{0}$.
Then there exists $\lambda_{T}\in\thh^\ast$ such that every weight of $T$ is of the form
$\lambda_{T}+m_1\delta_1+m_2\delta_2$ for some $m_1,m_2\in\Z$.
Extend $T$ to a module over
$\widetilde{\mathfrak b}:=\tg_0\oplus\tg_+$
by letting $\tg_+$ act trivially, and form the induced module
\[
    M(T):=\mathcal{U}(\tg)\otimes_{\mathcal{U}(\widetilde{\mathfrak b})}T.
\]
 One easily checks that $M(T)$ is a highest weight $\tg$-module and
\begin{align}\label{eq:weightmt}
    P(M(T))\subseteq\{\lambda_T-\alpha+m_1\delta_1+m_2\delta_2\mid \alpha\in Q^+,\ m_1,m_2\in\Z\}.
\end{align}
Moreover, the $\tg$-module $M(T)$ admits a unique irreducible quotient (cf.\ \cite[Theorem~3.5(ii)]{Chari}), which we denote by $L(T)$.

\begin{definition}\label{eq:definte}
A $\tg$-module $V$ is said to be integrable if it is a weight module and $E_{i,j}t^{\bm m}$ acts locally nilpotently on $V$ for all $1\leq i\ne j\leq N$ and $\bm m\in\Z^2$.
\end{definition}



For any $\tg$-module $V$, set \[
T_V := \{v \in V \mid \tg_+ v = 0\}. \]
\begin{proposition}\label{pr:isovlt}
Suppose that $V$ is an irreducible integrable $\tg$-module of level $\bm{0}$ with finite-dimensional weight spaces. Then
$T_V$ is an irreducible weight $\tg_0$-module of level $\bm{0}$ with finite-dimensional weight spaces. Furthermore, there is a canonical isomorphism
\[
    V\cong L(T_V).
\]
\end{proposition}
\begin{proof}
The first assertion follows from the same argument as in
\cite[Proposition~4.1 and Proposition~5.1(1)]{RaniBatra2026}. Then there is a canonical surjective $\tg$-module homomorphism
\[
    \pi\colon M(T_V)\longrightarrow V
\]
uniquely determined by $\pi(1\otimes t)=t$ for all $t\in T_V$. Since $L(T_V)$ is the unique irreducible quotient of $M(T_V)$, the second assertion follows immediately.
\end{proof}

Whenever $V$ is an irreducible integrable $\tg$-module of level $\bm{0}$ with finite-dimensional weight spaces, we fix a weight $\lambda \in P(T_V)$, which is unique up to $\Z\delta_1+\Z\delta_2$, and set $\lambda_V:=\lambda|_\h$. Each nonzero weight vector of $T_V$ generates an integrable highest weight $\mathfrak{sl}_N(\C)$-module, and therefore $\lambda_V\in P^{+}$. Moreover, $\lambda$ endows $T_V$ with a $\Z^2$-grading given by
\begin{align}\label{eq:gradtm}
T_V = \bigoplus_{\bm m=(m_1,m_2)\in\Z^2} (T_V)_{\bm m}
\qquad \bigl((T_V)_{\bm m} := V_{\lambda+m_1\delta_1+m_2\delta_2}\bigr).
\end{align}

\section{Quotient algebras arising from integrable modules}\label{sec:rank-one}
Fix an integer $i\in \{1,\dots,N-1\}$, and 
let $\widehat{\mathfrak{g}}^{(i)}$ denote the subalgebra of $\tg$ generated by the elements
\begin{align*}
    E_{i,i+1}a,\quad E_{i+1,i}a,\quad \mathbf{c}_j\qquad (a\in\C_q,\ j=1,2).
\end{align*} 
It admits a natural triangular decomposition
\begin{align*}
    \widehat{\mathfrak{g}}^{(i)}=\widehat{\mathfrak{g}}^{(i)}_{-}\oplus \widehat{\mathfrak{g}}^{(i)}_{0}\oplus\widehat{\mathfrak{g}}^{(i)}_+ \quad (\text{$\widehat{\mathfrak{g}}^{(i)}_{\pm}:=\tg_{\pm}\cap \widehat{\mathfrak{g}}^{(i)}$ and $\widehat{\mathfrak{g}}^{(i)}_0:=\tg_0\cap\widehat{\mathfrak{g}}^{(i)}$}).
\end{align*}
By the PBW theorem, we have the vector space decomposition
\[
    \mathcal{U}(\widehat{\mathfrak{g}}^{(i)})=\mathcal{U}(\widehat{\mathfrak{g}}_0^{(i)})\oplus \left(\widehat{\mathfrak{g}}_{-}^{(i)}\mathcal{U}(\widehat{\mathfrak{g}}^{(i)})+\mathcal{U}(\widehat{\mathfrak{g}}^{(i)})\widehat{\mathfrak{g}}_{+}^{(i)}\right).
\]
Let $\mathbf{p}\colon \mathcal{U}(\widehat{\mathfrak{g}}^{(i)})\to \mathcal{U}(\widehat{\mathfrak{g}}_0^{(i)})$ denote the corresponding projection.

We introduce the following formal power series in $\mathcal{U}(\widehat{\mathfrak{g}}_0^{(i)})[[z]]$:
\begin{equation}\label{eq:genfun}
\begin{aligned}
    \Lambda_i^{\pm}(z)&=\sum_{m=0}^{\infty}\Lambda_{i,\pm m}z^{m}:=\exp\left(-\sum_{k=1}^{\infty}\frac{E_{i,i}t_2^{\pm k}}{k}z^k\right),\\
    \Lambda_{-i}^{\pm}(z)&=\sum_{m=0}^{\infty}\Lambda_{-i,\pm m}z^{m}:=\exp\left(\sum_{k=1}^{\infty}\frac{E_{i+1,i+1}t_2^{\pm k}}{k}z^k\right),\\
     \widehat{\Lambda}_{i}^{\pm}(z)&=\sum_{m=0}^{\infty}\widehat{\Lambda}_{i,\pm m}z^m:=\exp\left(-\sum_{k=1}^{\infty}\frac{h_it_2^{\pm k}}{k}z^k\right).
\end{aligned}
\end{equation}
Then $\widehat{\Lambda}_{i}^{\pm}(z)=\Lambda_{i}^{\pm}(z)\Lambda_{-i}^{\pm}(z)$ and hence
    \begin{align*}
        \widehat{\Lambda}_{i,\pm m}=\sum_{k=0}^m\Lambda_{i,\pm k}\Lambda_{-i,\pm (m-k)},\qquad m\in\mathbb{N}.
    \end{align*}
    

Let $r,s\in\mathbb{N}$ be fixed, and let $I_{r,s}^{(i)}$ be the two-sided ideal of $\mathcal{U}(\widehat{\mathfrak{g}}_0^{(i)})$ generated by the following homogeneous elements:
\begin{enumerate}[label=(\arabic*)]
    \item $h_i-(r+s)1$, $\mathbf{c}_1$, $\mathbf{c}_2$;
    \item $\Lambda_{i,\pm a}$ and $\Lambda_{i,r}\Lambda_{i,-j}-\Lambda_{i,r-j}$ for $a>r\ge j\ge 0$;
    \item $\Lambda_{-i,\pm b}$ and $\Lambda_{-i,s}\Lambda_{-i,-j}-\Lambda_{-i,s-j}$ for $b>s\ge j\ge 0$;
    \item $\mathbf{p}\left(\bigl(\prod_{j=1}^kE_{i,i+1}t^{\bm m_j}\bigr)\bigl(\prod_{j=1}^kE_{i+1,i}t^{\bm n_j}\bigr)\right)$ for $k>r+s$ and $\bm m_j, \bm n_j\in\Z^2$ ($1\leq j\leq k$).
\end{enumerate}
For convenience, we still denote the image of $x\in \mathcal{U}(\widehat{\mathfrak{g}}_0^{(i)})$ in the quotient algebra $\mathcal{U}(\widehat{\mathfrak{g}}_0^{(i)})/I_{r,s}^{(i)}$ by $x$. Note that $\mathcal{U}(\widehat{\mathfrak{g}}_0^{(i)})$ is a $\Z^2$-graded subalgebra of $\mathcal{U}(\widetilde{\mathfrak{g}})$, and $I_{r,s}^{(i)}$ is a $\Z^2$-graded ideal.

For any unital associative $\C$-algebra $\A$ and $k\in\mathbb{N}$,  the symmetric group $S_k$ acts on $\A^{\otimes k}$ by permuting the tensor factors. Set
\begin{align*}
    S^k(\A):=\{a\in \A^{\otimes k}\mid \sigma(a)=a\text{ for all }\sigma\in S_k\}.
\end{align*}
Note that $\C_q^{\op}$ inherits a $\Z^2$-grading from \eqref{eq:gradcq} via $(\C_q^{\op})_{\bm m}:=\C(t^{\bm m})^{\op}$ ($\bm m\in\Z^2$). Together with \eqref{eq:gradcq}, this induces a natural $\Z^2$-grading on $\C_q^{\otimes r}\otimes (\C_q^{\op})^{\otimes s}$, of which
\[
    S^{r,s}(\C_q):=S^r(\C_q)\otimes S^s(\C_q^{\op})
\]
is a $\Z^2$-graded subalgebra.

The following result provides an explicit realization of the quotient algebra $\mathcal{U}(\widehat{\mathfrak{g}}_0^{(i)})/I_{r,s}^{(i)}$ (see \cite[Proposition~2.2 and Theorem~2.1]{Miki2005} and \cite[Proposition~5]{Miki2004}).

\begin{proposition}\label{pr:isohi}
There is a unique graded algebra isomorphism
\begin{align}\label{map-phi}
    \varphi_i\colon \mathcal{U}(\widehat{\mathfrak{g}}_0^{(i)})/I_{r,s}^{(i)}\longrightarrow S^{r,s}(\C_q)
\end{align}
such that for all $\bm{m}\in\Z^2\setminus\{\bm0\}$,
\begin{align}
    \varphi_i(E_{i,i}t^{\bm m})&= \sum_{j=1}^{r}1^{\otimes (j-1)}\otimes t^{\bm m}\otimes 1^{\otimes(r+s-j)},\\
    \varphi_i(E_{i+1,i+1}t^{\bm m})&= -\sum_{j=1}^{s}1^{\otimes (r+j-1)}\otimes (t^{\bm m})^{\op}\otimes 1^{\otimes(s-j)}.
\end{align}
\end{proposition}

The following is the main result of this section.

\begin{proposition}\label{pr:reshig}
Let $V$ be an irreducible integrable $\tg$-module of level $\bm{0}$ with finite-dimensional weight spaces. Then there exist unique $r_i,s_i\in\mathbb{N}$ such that
\[
    r_i+s_i=\lambda_V (h_i)\qquad\text{and}\qquad I_{r_i,s_i}^{(i)}v=0\quad \text{for all }v\in T_V.
\]
\end{proposition}
\begin{proof}
Set $n=\lambda_V(h_i)$. It is straightforward to see that $h_i-n1$, $\mathbf{c}_1$, and $\mathbf{c}_2$ act trivially on $T_V$. For each $m\in\Z$, write 
$\mathcal{U}_{m}:=\{v\in \mathcal{U}(\widehat{\mathfrak{g}}^{(i)})\mid [h_i,v]=2mv\}$.
Since $V$ is integrable, it follows that $\mathcal{U}_{-m}T_V=0$ for $m>n$ and then the subspace
\begin{align}\label{m>hi}
\mathbf{p}\left(\sum_{m>n}\mathcal{U}_{m}\mathcal{U}_{-m}\right)
\end{align}
of $\mathcal{U}(\widehat{\mathfrak{g}}_0^{(i)})$ annihilates $T_V$. In particular, the generators of $I_{r,s}^{(i)}$ listed in $(4)$ annihilate $T_V$ whenever $r+s=n$.

Let $I_{n}$ be the two-sided ideal of $\mathcal{U}(\widehat{\mathfrak{g}}_0^{(i)})$ generated by $h_i-n1$, $\mathbf{c}_1$, $\mathbf{c}_2$, and the subspace in \eqref{m>hi}. Then 
$T_V$ descends to an $\mathcal{A}_n$-module, where $\mathcal{A}_n:=\mathcal{U}(\widehat{\mathfrak{g}}_0^{(i)})/I_{n}.$
The arguments given in the proof of \cite[Proposition 4.4(1) and Lemma 4.7(2)]{Miki2005} (replacing the algebras by their classical analogues) show that the elements \[\epsilon_k:=\Lambda_{i,k}\Lambda_{-i,n-k}\Lambda_{i,-k}\Lambda_{-i,k-n} \quad (0\leq k\leq n)\] are pairwise orthogonal central idempotents in $\mathcal{A}_n$ satisfying $1=\sum_{k=0}^{n}\epsilon_k$. Consequently,
\begin{align}\label{eq:decom}
   \mathcal{A}_n=\bigoplus_{k=0}^{n}\mathcal{A}_n \epsilon_k
\end{align}
is a direct sum of subalgebras, and hence
\begin{align}\label{dectg0i}
    T_V=\bigoplus_{k=0}^{n}\epsilon_k T_V
\end{align}
as $\widehat{\mathfrak{g}}_0^{(i)}$-modules. In fact, \eqref{dectg0i} is a direct sum of $\tg_0$-modules.
Indeed, since each $\epsilon_k$ is homogeneous of degree $\bm0$,
it preserves every $\thh$-weight space of $T_V$
by \eqref{eq:gradtm}.
Moreover, by \eqref{eq:genfun}, it commutes with
$E_{j,j}t^{\bm m}$ for all $j\notin\{i,i+1\}$
and $\bm m\in\Z^2\setminus\{\bm0\}$.

Since $T_V$ is an irreducible $\tg_0$-module, there exists a unique $r_i\in\{0,1,\dots,n\}$ such that 
\begin{align}\label{ekt}
    \epsilon_k T_V=\delta_{k,r_i}T_V \qquad (k=0,1,\dots,n).
\end{align}
Then $T_V$ becomes an $\mathcal{A}_n \epsilon_{r_i}$-module. Set $s_i:=n-r_i$. By \cite[Proposition 4.4(3)]{Miki2005}, the relations
\begin{align*}
    \Lambda_{i,\pm a}=0,\quad \Lambda_{-i,\pm b}=0,\quad \Lambda_{i,r_i}\Lambda_{i,-j}=\Lambda_{i,r_i-j},\quad \Lambda_{-i,s_i}\Lambda_{-i,-t}=\Lambda_{-i,s_i-t}
\end{align*}
hold in $\mathcal{A}_n \epsilon_{r_i}$ and hence hold on $T_V$ as well, where $a>r_i\geq j\geq 0$ and $b>s_i\geq t\ge 0$. Consequently, $I_{r_i,s_i}^{(i)}T_V=0$ and the uniqueness follows from \eqref{ekt}.
\end{proof}

 \section{Structure of irreducible weight $\tg_0$-modules}\label{sec:5}

Let $k \ge 2$ be an integer, and let $B=(1+\delta_{i,j})_{1\le i,j\le k-1}$. Consider the $(2k-2)\times(2k-2)$ skew-symmetric integer matrix
\[
    C=\begin{pmatrix} 0 & B \\ -B & 0 \end{pmatrix}
\]
and the associated $(2k-2)\times(2k-2)$ matrix $Q=(q_{r,s})_{1\le r,s\le 2k-2}$ defined by $q_{r,s}:=q^{C_{r,s}}$. Denote by $\C_Q$ the associated quantum $(2k-2)$-torus, namely the unital associative algebra generated by $z_i^{\pm 1}, w_i^{\pm 1}$ ($1\le i\le k-1$) subject to the relations
\begin{equation}\label{eq:CQrelations}
\begin{gathered}
    z_iz_i^{-1}=z_i^{-1}z_i=1,\qquad w_iw_i^{-1}=w_i^{-1}w_i=1,\\
    z_iz_j=z_jz_i,\qquad w_iw_j=w_jw_i,\qquad z_iw_j=q^{1+\delta_{i,j}}w_jz_i
\end{gathered}
\end{equation}
for $1\le i,j\le k-1$. By \cite{BGK}, $\C_Q$ is a simple quantum $(2k-2)$-torus with center $\C$.

For $1\leq j\leq k$, define the following elements in $\C_q^{\otimes k}$:
\[
    x_j^{\pm 1}:=1^{\otimes (j-1)}\otimes t_1^{\pm 1}\otimes 1^{\otimes (k-j)},
    \qquad
    y_j^{\pm 1}:=1^{\otimes (j-1)}\otimes t_2^{\pm 1}\otimes 1^{\otimes (k-j)}.\]
Set $X_i:=x_ix_k^{-1}$ and $Y_i:=y_iy_k^{-1}$ ($1\leq i\leq k-1$) in the subalgebra $(\C_q^{\otimes k})_{\bm 0}$.

\begin{lemma}\label{lem:simCQ}
    The assignment
    \[
        z_i\mapsto X_i,\quad w_i\mapsto Y_i\qquad (i=1,\dots,k-1)
    \]
    determines an associative algebra isomorphism from $\C_Q$ to $(\C_q^{\otimes k})_{\bm{0}}$.
\end{lemma}
\begin{proof}
Since the elements $X_i,Y_i$ ($1\leq i\leq k-1$) satisfy \eqref{eq:CQrelations} and generate $(\C_q^{\otimes k})_{\bm{0}}$ together with their inverses, the assignment extends to  a surjective algebra homomorphism $\C_Q\to(\C_q^{\otimes k})_{\bm{0}}$. By the simplicity of $\C_Q$, it is also injective and hence an isomorphism.
\end{proof}

\begin{lemma}\label{le:nograded}
Let $k\geq 2$ be an integer.
Then $(S^k(\C_q))_{\bm{0}}$ is an infinite-dimensional simple algebra. In particular, $S^k(\C_q)$ has no unital $\Z^2$-graded module $M=\bigoplus_{\bm m\in\Z^2}M_{\bm m}$ with $0<\dim M_{\bm 0}<\infty$.
\end{lemma}
\begin{proof}
Since $(S^k(\C_q))_{\bm{0}}=\big((\C_q^{\otimes k})_{\bm{0}} \big)^{S_k}$, it is infinite-dimensional. By Lemma~\ref{lem:simCQ}, $(\C_q^{\otimes k})_{\bm{0}}$ is a simple domain with center $\C$, which implies that every finite-order inner automorphism of $(\C_q^{\otimes k})_{\bm{0}}$ is the identity, cf.\ \cite[Theorem~7.1(ii)]{GuralnickMontgomery1994}. Combining these facts with \cite[Corollary~2.6]{Montgomery1980}, we conclude that $(S^k(\C_q))_{\bm{0}}$ is simple.

Suppose that $M=\bigoplus_{\bm m\in\Z^2}M_{\bm m}$ is a unital $\Z^2$-graded $S^k(\C_q)$-module with $0<\dim M_{\bm 0}<\infty$. Then $M_{\bm 0}$ is a nonzero unital $(S^k(\C_q))_{\bm{0}}$-module. This induces a unital injective algebra homomorphism
\[
    (S^k(\C_q))_{\bm{0}}\longrightarrow \End_{\C}(M_{\bm 0}),
\]
contradicting the fact that $(S^k(\C_q))_{\bm{0}}$ is infinite-dimensional.
\end{proof}

Fix $r,s\in\{0,1\}$ and consider the $\Z^2$-graded associative algebra
\[
    \mathcal{A}^{r,s}:=S^{r,s}(\C_q)=\C_q^{\otimes r}\otimes(\C_q^{\mathrm{op}})^{\otimes s}.
\]
If $rs=0$, let $T^{r,s}$ be the $\Z^2$-graded left regular $\mathcal{A}^{r,s}$-module, that is, $T^{0,0}=\C$, $T^{1,0}=\C_q$, and $T^{0,1}=\C_q^{\mathrm{op}}$. If $rs=1$, for each $\bm u\in(\C^\times)^2$, let $T^{1,1}(\bm u)$ be the $\Z^2$-graded $\mathcal{A}^{1,1}$-module with underlying vector space $\C_q$ and action
\begin{align}\label{eq:actwiars}
    (a\otimes b^{\mathrm{op}})\cdot w = aw\tau_{\bm u}(b) \qquad (a,b,w\in\C_q),
\end{align}
where $\tau_{\bm u}$ is defined in \eqref{eq:tau}. Observe that these $\mathcal{A}^{r,s}$-modules are all graded simple with one-dimensional homogeneous components of degree $\bm 0$. Conversely, we have the following result.

\begin{lemma}\label{le:structureT}
Let $M = \bigoplus_{\bm m \in \Z^2} M_{\bm m}$ be a unital graded simple $\mathcal{A}^{r,s}$-module with $0<\dim M_{\bm 0}<\infty$. Then, as a graded $\mathcal{A}^{r,s}$-module, $M$ is isomorphic to $T^{r,s}$ if $rs=0$, and to $T^{1,1}(\bm u)$ for some $\bm u\in(\C^{\times})^2$ if $rs=1$.
\end{lemma}
\begin{proof}
The case $(r,s)=(0,0)$ is straightforward. Assume now that $(r,s)\neq (0,0)$. Since $M$ is graded simple and $M_{\bm 0}\ne 0$,  $M_{\bm 0}$ is a simple $(\mathcal{A}^{r,s})_{\bm 0}$-module and $M=\mathcal{A}^{r,s}M_{\bm 0}$. In particular,
\begin{align}\label{eq:Mm}
    M_{\bm m}=(\mathcal{A}^{r,s})_{\bm m}M_{\bm 0}
\end{align}
for every $\bm m\in\Z^2$. Moreover, since each $(\mathcal{A}^{r,s})_{\bm m}$ contains an invertible element, we have $\dim M_{\bm m}=\dim M_{\bm 0}<\infty$.

If $(r,s)=(1,0)$ or $(0,1)$, then $(\mathcal{A}^{r,s})_{\bm 0}=\C 1$ and hence $\dim M_{\bm m}=\dim M_{\bm 0}=1$ for all $\bm m\in\Z^2$. For every nonzero element $v_{\bm 0}\in M_{\bm 0}$, \eqref{eq:Mm} implies that the map
\[
    T^{r,s}=\mathcal{A}^{r,s}\longrightarrow M,\qquad a\longmapsto av_{\bm 0}
\]
is a graded $\mathcal{A}^{r,s}$-module isomorphism.

It remains to consider the case $(r,s)=(1,1)$. Note that $(\mathcal{A}^{1,1})_{\bm 0}$ is a commutative algebra generated by the invertible elements
\[
    \bm{t}_1:=t_1^{-1}\otimes t_1^{\mathrm{op}},\qquad \bm{t}_2:=t_2^{-1}\otimes t_2^{\mathrm{op}}
\]
as well as their inverses. By Schur's lemma, 
there exist a nonzero vector $v_{\bm 0}\in M_{\bm 0}$ and $\bm u=(u_1,u_2)\in(\C^{\times})^2$ such that $M_{\bm 0}=\C v_{\bm 0}$, $\bm{t}_1v_{\bm 0}=u_1 v_{\bm 0}$, and $\bm{t}_2v_{\bm 0}=u_2 v_{\bm 0}$. Since $t^{\bm m}\otimes 1$ is invertible and $\dim M_{\bm m}=\dim M_{\bm 0}=1$ for all $\bm m\in\Z^2$, the map
\begin{align}\label{isors11}
    \psi\colon T^{1,1}(\bm u)\longrightarrow M,\qquad w\longmapsto(w\otimes 1)v_{\bm 0}
\end{align}
is an isomorphism of graded vector spaces. Moreover, $\psi((a\otimes 1)\cdot w)=(a\otimes 1)\psi(w)$ for all $a,w\in\C_q$, and for $j\in\{1,2\}$,
\[
    \bm{t}_j^{\pm 1}\psi(w)
    =(t_j^{\mp 1}wt_j^{\pm 1}\otimes 1)\bm{t}_j^{\pm 1}v_{\bm 0}
    =(t_j^{\mp 1}w\tau_{\bm u}(t_j^{\pm 1})\otimes 1)v_{\bm 0}
    =\psi(\bm{t}_j^{\pm 1}\cdot w).
\]
Since $\mathcal{A}^{1,1}$ is generated by $\C_q\otimes 1$ and $\bm{t}_1^{\pm 1},\bm{t}_2^{\pm 1}$, $\psi$ is a graded $\mathcal{A}^{1,1}$-module isomorphism. This completes the proof.
\end{proof}

We now lift the above $\Z^2$-graded $\mathcal{A}^{r,s}$-modules  to weight $\tg_0$-modules of level $\bm 0$. Let
\[
    \widehat{\g}_0:=\tg_0\cap\widehat{\g}
    =\h\oplus\C\mathbf{c}_1\oplus\C\mathbf{c}_2
    \oplus\bigoplus_{i=1}^N\bigoplus_{\bm m\in\Z^2\setminus\{\bm 0\}}\C E_{i,i}t^{\bm m},
\]
so that $\tg_0=\widehat{\g}_0\oplus\C\mathbf{d}_1\oplus\C\mathbf{d}_2$. We claim that there is a surjective $\Z^2$-graded algebra homomorphism
\[
    \Phi_{r,s}\colon \mathcal{U}(\widehat{\g}_0)\longrightarrow \mathcal{A}^{r,s}
\]
determined by $\Phi_{r,s}(\mathbf{c}_k)=0$ ($k=1,2$), $\Phi_{r,s}(h_j)=(r\delta_{j,1}+s\delta_{j,N-1})1$ ($1\le j\le N-1$), and, for all $\bm m\in\Z^2\setminus\{\bm 0\}$,
\begin{align}\label{eq:Phirs}
    \Phi_{r,s}(E_{i,i}t^{\bm m})=
    \begin{cases}
        t^{\bm m}\otimes 1^{\otimes s} & \text{if } i=1 \text{ and } r=1,\\
        -1^{\otimes r}\otimes (t^{\bm m})^{\mathrm{op}} & \text{if } i=N \text{ and } s=1,\\
        0 & \text{otherwise.}
    \end{cases}
\end{align}
Indeed, when $N=2$ we have $\widehat{\g}_0=\widehat{\g}_0^{(1)}$ and $\Phi_{r,s}$ is simply the composition of the canonical projection $\mathcal{U}(\widehat{\g}_0^{(1)})\twoheadrightarrow \mathcal{U}(\widehat{\g}_0^{(1)})/I_{r,s}^{(1)}$ with $\varphi_1$  (see \eqref{map-phi}). When $N\ge 3$, consider the $\Z^2$-graded algebra homomorphisms
\[
    \mathcal{U}(\widehat{\g}_0^{(i)})\twoheadrightarrow
    \mathcal{U}(\widehat{\g}_0^{(i)})/I_{r_i,s_i}^{(i)}
    \xrightarrow{\;\varphi_i\;}\mathcal{A}^{r_i,s_i}\hookrightarrow \mathcal{A}^{r,s}
    \qquad (1\le i\le N-1)
\]
given by Proposition~\ref{pr:isohi}, where $(r_1,s_1)=(r,0)$, $(r_{N-1},s_{N-1})=(0,s)$, and $(r_i,s_i)=(0,0)$ for $2\le i\le N-2$. By gluing these maps together, we get the desired homomorphism $\Phi_{r,s}$.

Given any $\Z^2$-graded $\mathcal{A}^{r,s}$-module $M=\bigoplus_{\bm m\in\Z^2}M_{\bm m}$ and any $\bm\beta=(\beta_1,\beta_2)\in\C^2$, pulling back the action along $\Phi_{r,s}$ makes $M$ a $\widehat{\g}_0$-module of level $\bm 0$, which extends to a weight $\tg_0$-module $M_{\bm\beta}$ of level $\bm 0$ via
\[
    \mathbf{d}_k\cdot w=(m_k+\beta_k)w
    \qquad (w\in M_{\bm m},\ \bm m=(m_1,m_2)\in\Z^2,\ k=1,2).
\]
Applying this construction to the graded simple $\mathcal{A}^{r,s}$-modules $T^{0,0}$, $T^{1,0}$, $T^{0,1}$, and $T^{1,1}(\bm v)$ ($\bm v\in(\C^\times)^2$), we obtain the irreducible weight $\tg_0$-modules
\[
    T^{0,0}_{\bm\beta},\qquad T^{1,0}_{\bm\beta},\qquad T^{0,1}_{\bm\beta},\qquad T^{1,1}_{\bm\beta}(\bm v):=(T^{1,1}(\bm v))_{\bm\beta}.
\]
As $\Z^2$-graded vector spaces, we have $T^{0,0}_{\bm\beta}=\C$ and $T^{1,0}_{\bm\beta}=T^{0,1}_{\bm\beta}=T^{1,1}_{\bm\beta}(\bm v)=\C[t_1^{\pm 1},t_2^{\pm 1 }]$. Under this identification, the $\tg_0$-actions obtained from \eqref{eq:actwiars} and \eqref{eq:Phirs} are summarized in the following table:
\begin{equation}\label{eq:actthht}
\renewcommand{\arraystretch}{1.5}
\begin{tabular}{c|c|c|c|c}
\hline
& $T^{0,0}_{\bm\beta}$
& $T^{1,0}_{\bm\beta}$
& $T^{0,1}_{\bm\beta}$
& $T^{1,1}_{\bm\beta}(\bm v)$\\
\hline
$E_{i,i}t^{\bm m}$
& $0$
& $\delta_{i,1}L_{t^{\bm m}}$
& $-\delta_{i,N}L_{(t^{\bm m})^{\mathrm{op}}}$
& $\delta_{i,1}L_{t^{\bm m}}-\delta_{i,N}L_{(\tau_{\bm v}(t^{\bm m}))^{\mathrm{op}}}$ \\
$h_j$
& $0$
& $\delta_{j,1}$
& $\delta_{j,N-1}$
& $\delta_{j,1}+\delta_{j,N-1}$ \\
$\mathbf{c}_k$
& $0$
& $0$
& $0$
& $0$ \\
$\mathbf{d}_k$
& $\beta_k$
& $\beta_k+t_k\frac{\partial}{\partial t_k}$
& $\beta_k+t_k\frac{\partial}{\partial t_k}$
& $\beta_k+t_k\frac{\partial}{\partial t_k}$ \\
\hline
\end{tabular}
\end{equation}
\noindent Here $1\leq i\leq N$, $1\leq j\leq N-1$, $k=1,2$, and $\bm m\in\Z^2\setminus\{\bm 0\}$. For $a\in\C_q$, $L_a$ and $L_{a^{\mathrm{op}}}$ denote left multiplication by $a$ in $\C_q$ and by $a^{\mathrm{op}}$ in $\C_q^{\mathrm{op}}$, respectively. 

The following theorem shows that the $\tg_0$-modules constructed above exhaust all $T_V$ arising in Proposition~\ref{pr:isovlt} up to isomorphism.

\begin{theorem}\label{th:claT}
Let $V$ be an irreducible integrable $\tg$-module of level $\bm 0$ with finite-dimensional weight spaces. Then as a $\tg_0$-module, $T_V$ is isomorphic  to one of
\[
    T^{0,0}_{\bm\beta},\qquad T^{1,0}_{\bm\beta},\qquad T^{0,1}_{\bm\beta},\qquad T^{1,1}_{\bm\beta}(\bm v)
\]
for some $\bm v\in(\C^{\times})^2$, where $\bm\beta=(\lambda(\mathbf{d}_1),\lambda(\mathbf{d}_2))$ for the fixed weight $\lambda\in P(T_V)$.
\end{theorem}
\begin{proof}
Let $r_i,s_i\in\mathbb N$ ($1\le i<N$)
be as in Proposition~\ref{pr:reshig}.
For $2\le i\le N-1$, the defining
relations of $I_{r_i,s_i}^{(i)}$ and $I_{r_{i-1},s_{i-1}}^{(i-1)}$
show that $\Lambda_i^+(z)$ and $\Lambda_{-(i-1)}^+(z)$ act on $T_V$
as polynomials of degrees $r_i$ and $s_{i-1}$, respectively,
with invertible leading coefficients. This, together with 
  $\Lambda_i^{+}(z)\Lambda_{-(i-1)}^{+}(z)=1$, implies that $r_i=s_{i-1}=0$ for $2\leq i\leq N-1$.

  Set $r=r_1$ and $s=s_{N-1}$.
By Propositions~\ref{pr:isohi} and~\ref{pr:reshig}
with $i=1$ (resp.\ $i=N-1$),
 $T_V$ is a unital $\Z^2$-graded $S^{r}(\C_q)$-module  (resp.\ $S^{s}(\C_q^{\mathrm{op}})$-module). Note that $0<\dim(T_V)_{\bm0}<\infty$ and $\C_q^{\op}\cong\C_{q^{-1}}$ as graded algebras. Then Lemma~\ref{le:nograded} implies that $r,s\in\{0,1\}$.

Since $\mathbf d_1$ and $\mathbf d_2$ act by scalars
on each homogeneous component of $T_V$, every graded $\mathcal U(\widehat{\g}_0)$-submodule
of $T_V$ is a $\tg_0$-submodule. 
Then Proposition~\ref{pr:isovlt} implies that $T_V$ is graded simple as a $\mathcal{U}(\widehat{\mathfrak{g}}_0)$-module. Moreover, since the actions of $\C_q^{\otimes r}$ and $(\C_q^{\op})^{\otimes s}$ on $T_V$ commute, it follows from Proposition~\ref{pr:isohi} and the construction of $\Phi_{r,s}$ that the $\mathcal U(\widehat{\g}_0)$-action on $T_V$ factors through $\Phi_{r,s}$. Consequently, $T_V$ is a unital graded simple $\mathcal{A}^{r,s}$-module with $0<\dim (T_V)_{\bm 0}<\infty$. The assertion now follows from Lemma~\ref{le:structureT} and \eqref{eq:gradtm}.
\end{proof}

\section{Proof of Theorem \ref{thm:main-intro}}\label{sec:6}
We begin with some notation. Let $\bm\beta\in\C^2$. Fix the homogeneous basis
\[
    \{e_it^{\bm m}\mid 1\leq i\leq N,\ \bm{m}\in\Z^2\}
\]
of $(\C_q^N)_{\bm\beta}$, where $e_it^{\bm m}$ denotes the column vector with $t^{\bm m}$ in the $i$-th entry and $0$ elsewhere. Denote by $\{e_i^\ast t^{\bm m} \mid 1\leq i\leq N,\ \bm{m}\in\Z^2\}$ the corresponding dual basis of $(\C_q^N)_{\bm\beta}^\vee$, so that
\[
    (e_i^\ast t^{\bm m})(e_jt^{\bm n})=\delta_{i,j}\delta_{\bm m,\bm n}
    \qquad (1\le i,j\leq N,\ \bm m,\bm n\in\Z^2).
\]

 Set $\bm 1:=(1,1)$. Let $\bm u\in(\C^\times)^2\setminus(q^\Z\times q^\Z)$ and let $W$ be any of the five $\tg$-modules in \eqref{eq:moducla}. We associate a homogeneous vector $v_W\in W$ and an irreducible weight $\tg_0$-module $T(W)$ as in the following table:
\begin{equation}\label{eq:isoTW}
\renewcommand{\arraystretch}{1.35}
\begin{tabular}{c|ccccc}
\hline
$W$ & $\C_{\bm\beta}$ & $(\C_q^N)_{\bm\beta}$ & $(\C_q^N)_{\bm\beta}^\vee$ & $\mathfrak{sl}_N(\C_q)_{\bm\beta}$ & $\mathfrak{gl}_N(\C_q)^{\tau_{\bm u}}_{\bm\beta}$ \\
\hline
$v_W$ & $1$ & $e_1$ & $e_N^\ast$ & $E_{1,N}$ & $E_{1,N}$ \\
$T(W)$ & $T^{0,0}_{\bm\beta}$ & $T^{1,0}_{\bm\beta}$ & $T^{0,1}_{\bm\beta}$ & $T^{1,1}_{\bm\beta}(\bm 1)$ & $T^{1,1}_{\bm\beta}(\bm u)$ \\
\hline
\end{tabular}
\end{equation}

\begin{lemma}\label{pr:cyclic}
We have 
\[W=\mathcal{U}(\g)v_W=\mathcal{U}(\tg)v_W.\]
\end{lemma}
\begin{proof}
It suffices to prove that 
\[W=\mathcal{U}(\g)v_W.\]
The assertion is immediate for the first three families
in \eqref{eq:moducla}, while it follows from the simplicity of $\mathfrak{sl}_N(\C_q)$  (see \cite{BGK}) whenever 
 $W=\mathfrak{sl}_N(\C_q)_{\bm\beta}$.
 
Now suppose that $W=\mathfrak{gl}_N(\C_q)^{\tau_{\bm u}}_{\bm\beta}$.
Let $\bm m\in\Z^2$. Then we have $E_{1,N}t^{\bm m}\in\mathcal{U}(\g)v_W$, since $E_{1,N}t^{\bm m}=(E_{1,1}t^{\bm m})\cdot E_{1,N}$ whenever $\bm m\ne\bm 0$.
Viewed as an $\mathfrak{sl}_N(\C)$-module by restriction, $\mathfrak{sl}_N(\C)t^{\bm m}$ is isomorphic to the irreducible adjoint module and thus generated by $E_{1,N}t^{\bm m}$. Consequently,
\begin{align}\label{eq1}
    \sum_{i=1}^{N-1}\sum_{\bm n\in\Z^2}\C h_it^{\bm n}+\sum_{1\leq i\neq j\leq N}\sum_{\bm n\in\Z^2}\C E_{i,j}t^{\bm n}\subseteq \mathcal{U}(\g)v_W.
\end{align}
It remains to verify that $E_{1,1}t^{\bm m}\in\mathcal{U}(\g)v_W$. 

Since $\bm u\notin q^{\Z}\times q^{\Z}$, we may choose $k\in\{1,2\}$ such that
\[
    \eta_k(\bm m):=1-u_kq^{m_1\delta_{k,2}-m_2\delta_{k,1}}\neq 0.
\]
Then
\[
(E_{1,1}t_k)\cdot(E_{1,1}t_k^{-1}t^{\bm m}-E_{2,2}t_k^{-1}t^{\bm m})
=\eta_k(\bm m)
E_{1,1}t^{\bm m}\neq 0,
\]
and therefore $E_{1,1}t^{\bm m}\in\mathcal{U}(\g)v_W$ by \eqref{eq1}, as desired.
\end{proof}

Recall that \[T_W=\{v\in W\mid \tg_+v=0\}.\]
\begin{lemma}\label{le:tmfive}
    We have $T_W=  \mathcal{U}(\tg_0)v_W \cong T(W)$ as $\tg_0$-modules.
\end{lemma}
\begin{proof}
A direct computation shows that
      \begin{align}\label{eq:ug0vm}
   \mathcal{U}(\tg_0)v_W =
       \begin{cases}
           \C 1,&\text{if }W=\C_{\bm\beta},\\
           \sum_{\bm m\in\Z^2}\C e_1t^{\bm m}, &\text{if }W=(\C_q^N)_{\bm\beta},\\
           \sum_{\bm m\in\Z^2}\C e_N^\ast t^{\bm m}, &\text{if }W=(\C_q^N)_{\bm\beta}^\vee,\\
           \sum_{\bm m\in\Z^2}\C E_{1,N}t^{\bm m}, &\text{if }W=\mathfrak{sl}_N(\C_q)_{\bm\beta}\text{ or }\mathfrak{gl}_N(\C_q)^{\tau_{\bm u}}_{\bm\beta},
       \end{cases}
   \end{align}
and it follows that $\mathcal{U}(\tg_0)v_W\subseteq T_W$. For the first three classes in \eqref{eq:moducla}, the reverse inclusion is immediate. Moreover, there are natural $\tg_0$-module isomorphisms from $\mathcal{U}(\tg_0)v_W$ to $T(W)$ by \eqref{eq:ug0vm} under the assignments 
\[1\mapsto 1,\quad e_1t^{\bm m}\mapsto t^{\bm m},\quad e_N^\ast t^{\bm m}\mapsto q^{-m_1m_2}t^{-\bm m}\quad (\bm m\in\Z^2),\]
respectively. 
 
     Assume that $W=\mathfrak{sl}_N(\C_q)_{\bm\beta}$ or $ \mathfrak{gl}_N(\C_q)^{\tau_{\bm u}}_{\bm\beta}$. Let $v$ be a nonzero weight vector in $T_W$ of degree $\bm m$.  Since $v$ is annihilated by all $E_{i,j}$ for $1\leq i<j\leq N$, it follows that 
     \begin{align}\label{eq:vform}
         v=aE_{1,N}t^{\bm m} \quad\textrm{or}\quad v=b\sum_{i=1}^NE_{i,i}t^{\bm m}
     \end{align}
for some  $a,b\in\C^{\times}$.  The latter case cannot occur. Indeed, if $v$ is of the second form, then $\bm m\neq \bm 0$ provided that $W=\mathfrak{sl}_N(\C_q)_{\bm\beta}$. For $k\in \{1,2\}$ and $\bm m\in\Z^2$, set
\begin{align*}
    \eta^W_k(\bm m):=\begin{cases}
        1-q^{m_1\delta_{k,2}-m_2\delta_{k,1}},&\mbox{if }W=\mathfrak{sl}_N(\C_q)_{\bm\beta},\\
        1-u_kq^{m_1\delta_{k,2}-m_2\delta_{k,1}},&\mbox{if }W=\mathfrak{gl}_N(\C_q)_{\bm\beta}^{\tau_{\bm u}}.
    \end{cases}
\end{align*}
Then 
\begin{align*}
    (\eta^W_1(\bm m),\eta^W_2(\bm m))=\bm 0\iff W=\mathfrak{sl}_N(\C_q)_{\bm\beta}\textrm{ and }\bm m=\bm 0.
\end{align*}
This shows that 
\[
    (E_{1,2}t_k)\cdot\Bigl(\sum_{i=1}^NE_{i,i}t^{\bm m}\Bigr)=\eta^W_k(\bm m)E_{1,2}t_kt^{\bm m}\neq 0
\]
for some $k\in\{1,2\}$, a contradiction. Thus $T_W=  \mathcal{U}(\tg_0)v_W$.

Finally, consider the $\thh$-module isomorphism 
\begin{align}\label{eq:ugovmtm}
    T_W\to T(W),\qquad E_{1,N}t^{\bm m}\mapsto t^{\bm m}\qquad (\bm m\in\Z^2).
\end{align} 
For $1\leq i\leq N$, $\bm m\in\Z^2$, and $\bm n\in\Z^2\setminus\{\bm 0\}$, we obtain
\[
    (E_{i,i}t^{\bm n})\cdot(E_{1,N}t^{\bm m}) =
    \begin{cases}
        \delta_{i,1}E_{1,N}\bigl(L_{t^{\bm n}}(t^{\bm m})\bigr)-\delta_{i,N}E_{1,N}\bigl(L_{(t^{\bm n})^{\mathrm{op}}}(t^{\bm m})\bigr), & \text{if } W=\mathfrak{sl}_N(\C_q)_{\bm\beta},\\
        \delta_{i,1}E_{1,N}\bigl(L_{t^{\bm n}}(t^{\bm m})\bigr)-\delta_{i,N}E_{1,N}\bigl(L_{(\tau_{\bm u}(t^{\bm n}))^{\mathrm{op}}}(t^{\bm m})\bigr), & \text{if } W=\mathfrak{gl}_N(\C_q)^{\tau_{\bm u}}_{\bm\beta}.
    \end{cases}
\]
   This together with \eqref{eq:actthht} shows that 
\eqref{eq:ugovmtm} is a $\tg_0$-module isomorphism, as required.
\end{proof}

Note that a highest weight $\tg$-module $V$ is irreducible if and only if $T_V$ is irreducible as a $\tg_0$-module. As a consequence of Lemmas~\ref{pr:cyclic} and~\ref{le:tmfive}, we obtain the following result.

\begin{corollary}\label{cor:irrW}
The $\tg$-module $W$ is an irreducible highest weight module such that
\begin{equation}\label{eq:LTW}
    W\cong L(T_W)\cong L(T(W)).
\end{equation}
\end{corollary}

We can now determine the irreducible highest weight $\tg$-module $L(T)$ for all irreducible weight $\tg_0$-modules $T$ classified in Section~\ref{sec:5}. 

\begin{proposition}\label{pr:isoLT}
As $\tg$-modules, we have
\[L(T^{0,0}_{\bm\beta})\cong \C_{\bm\beta},\qquad L(T^{1,0}_{\bm\beta})\cong (\C_q^N)_{\bm\beta},\qquad L(T^{0,1}_{\bm\beta})\cong (\C_q^N)_{\bm\beta}^\vee,\]
and for $\bm v\in (\C^\times)^2$,
\begin{align*}
L(T^{1,1}_{\bm\beta}(\bm v))\cong
    \begin{cases}
    \mathfrak{sl}_N(\C_q)_{\bm\beta-\bm m},&\mbox{if }\bm v=(q^{-m_2},q^{m_1})\text{ for some }\bm m\in\Z^2,\\
    \mathfrak{gl}_N(\C_q)^{\tau_{\bm v}}_{\bm\beta}, &\mbox{if }\bm v\notin q^\Z\times q^\Z.
    \end{cases}   
\end{align*}
\end{proposition}
\begin{proof}
In view of \eqref{eq:LTW}, it remains to show that 
\begin{align*}
    L(T^{1,1}_{\bm\beta}(\bm v))\cong \mathfrak{sl}_N(\C_q)_{\bm\beta-\bm m}
\end{align*}
if $\bm v=(q^{-m_2},q^{m_1})$ for some $\bm 0\ne \bm m\in\Z^2$. Furthermore, by applying \eqref{eq:LTW} with $W=\mathfrak{sl}_N(\C_q)_{\bm\beta - \bm m}$, we see that $\mathfrak{sl}_N(\C_q)_{\bm\beta-\bm m}\cong L(T_{\bm\beta-\bm m}^{1,1}(\bm 1))$ and therefore it suffices to prove that 
$T^{1,1}_{\bm\beta}(\bm v)\cong T_{\bm\beta-\bm m}^{1,1}(\bm 1)$ as $\tg_0$-modules.

Recall the operators $L_a$ and $L_{a^{\mathrm{op}}}$ ($a\in\C_q$) from \eqref{eq:actthht}, and consider the linear isomorphism
\begin{equation}\label{eq:isoqz}
 L_{(t^{\bm m})^{\mathrm{op}}}\colon
 T^{1,1}_{\bm\beta}(\bm v)\longrightarrow
 T^{1,1}_{\bm\beta-\bm m}(\bm1).
\end{equation}
One easily checks that this map is an $\thh$-module homomorphism 
and  commutes with $L_{t^{\bm n}}$ for $\bm n\in\Z^2\setminus\{\bm 0\}$. 
In addition, it follows from $\tau_{\bm v}(t^{\bm  n})=t^{\bm m}t^{\bm n}(t^{\bm m})^{-1}$
that
\[
    L_{(t^{\bm m})^{\mathrm{op}}}L_{(\tau_{\bm v}(t^{\bm n}))^{\mathrm{op}}}L_{((t^{\bm m})^{-1})^{\mathrm{op}}}
    =L_{((t^{\bm m})^{-1}\tau_{\bm v}(t^{\bm n})t^{\bm m})^{\mathrm{op}}}
    =L_{(t^{\bm n})^{\mathrm{op}}}.
\]
In view of \eqref{eq:actthht}, this gives that \eqref{eq:isoqz}
is a $\tg_0$-module isomorphism, as desired.

\end{proof}

\noindent\textbf{Proof of Theorem \ref{thm:main-intro}.}
 By Corollary \ref{cor:irrW}, $W$ is an irreducible weight $\tg$-module. By definition, $W$ has  finite-dimensional weight spaces and trivial central action.  Moreover, for all $v\in W$, $1\leq i\neq j\leq N$, and $\bm m\in\Z^2$, a direct computation gives
\[
    (E_{i,j}t^{\bm m})^3\cdot v=0,
\]
so $W$ is integrable. This proves the first assertion. 

Conversely, let $V$ be an irreducible integrable
$\tg$-module of level $\bm0$
with finite-dimensional weight spaces.
By Proposition~\ref{pr:isovlt}, $V\cong L(T_V)$. Then the second assertion follows from 
Theorem~\ref{th:claT} and Proposition~\ref{pr:isoLT}
immediately.\qed


\begin{remark}
By comparing the associated $\tg_0$-modules $T_W$, one sees that $\tg$-modules from distinct families in \eqref{eq:moducla} are pairwise non-isomorphic, and within each family the isomorphism classes are determined by the following equivalence relations:
\begin{gather*}
\begin{aligned}
    \C_{\bm\beta}\cong\C_{\bm\gamma}
        &\iff \bm\beta=\bm\gamma,
        &\qquad
    \mathfrak{sl}_N(\C_q)_{\bm\beta}\cong\mathfrak{sl}_N(\C_q)_{\bm\gamma}
        &\iff \bm\beta=\bm\gamma,\\
    (\C_q^N)_{\bm\beta}\cong (\C_q^N)_{\bm\gamma}
        &\iff \bm\beta-\bm\gamma\in\Z^2,
        &\qquad
    (\C_q^N)^\vee_{\bm\beta}\cong (\C_q^N)^\vee_{\bm\gamma}
        &\iff \bm\beta-\bm\gamma\in\Z^2,
\end{aligned}\\
    \mathfrak{gl}_N(\C_q)^{\tau_{\bm u}}_{\bm\beta}
    \cong \mathfrak{gl}_N(\C_q)^{\tau_{\bm v}}_{\bm\gamma}
    \iff
    \bm\beta-\bm\gamma\in\Z^2
    \quad\text{and}\quad
    (u_1,u_2)=(v_1q^{\gamma_2-\beta_2},v_2q^{\beta_1-\gamma_1}),
\end{gather*}
where $\bm\beta,\bm\gamma\in\C^2$ and $\bm u,\bm v\in (\C^\times)^2\setminus(q^\Z\times q^\Z)$.
\end{remark}

\section*{Acknowledgment}
 Xin Huang was supported by the National Natural Science Foundation of China (Grant No. 12526548). 
 During the preparation of this manuscript, the authors used ChatGPT (OpenAI) to assist with constructing and checking proofs, language editing, and LaTeX formatting. The authors carefully reviewed and verified all AI-assisted suggestions and take full responsibility for the content of this manuscript.

\end{document}